\documentclass[11pt]{amsart}

\usepackage{amsmath,amssymb,amsfonts}
\usepackage{microtype}
\usepackage[numbers,square]{natbib}
\usepackage[hidelinks]{hyperref}

\setcitestyle{citesep={,}}

\newcommand{\N}{\mathbb N}
\newcommand{\Z}{\mathbb Z}
\newcommand{\ap}{\operatorname{Ap}}

\theoremstyle{plain}
\newtheorem{theorem}{Theorem}[section]
\newtheorem{proposition}[theorem]{Proposition}
\newtheorem{lemma}[theorem]{Lemma}

\begin{document}

\title[Cubic Shadows and Wilf's Conjecture]{Cubic Shadows, Eliahou Numbers, and Wilf's Conjecture}

\author{Neil Panse}
\address{Unaffiliated}
\email{neilpanse@gmail.com}

\begin{abstract}
Wilf's conjecture has remained open since 1978. The first conductor depth at which the Eliahou number $W_0(S)$ can be negative is four. In 2019, Eliahou and Fromentin made two conjectures about numerical semigroups of this depth. We prove their first conjecture by giving the stronger bound
\[
W_0(S) \geq - \binom{|X_1| + 1}{3} \geq - \binom{e_L}{3},
\]
where $X_1$ is the first nonzero Ap\'ery slice and $e_L$ is the number of primitive elements below the conductor. We determine exactly when $W_0(S) = -\binom{e_L}{3}$. We also disprove their second conjecture on the minimum of $W_0 - \rho$ by giving infinitely many counterexamples for every $e_L \geq 3$.
\end{abstract}


\maketitle

\section{Introduction}
Let $\N = \{0, 1, 2, \ldots\}$. A numerical semigroup is a submonoid $S\subseteq\N$ with only finitely many natural numbers missing from $S$. These missing numbers are called gaps, and the number of gaps is the genus of $S$. Let $P$ be the set of all the minimal generators in $S$ (also called primitives). The smallest element of $P$ is called the multiplicity $m$, and $e = |P|$, i.e. the number of elements in $P$. The conductor $c$ is the least integer such that $c + \N \subseteq S$. Put
\[
	L = S \cap [0, c).
\]
Wilf asked in 1978 whether
\[
	W(S) := e|L| - c \geq 0
\]
always holds \citep{Wilf1978}. This is now often recalled as Wilf's conjecture.

Almost everybody believes that Wilf's conjecture is true. The verification up to genus 100~\citep{DelgadoEliahouFromentin2025} no doubt strengthened this belief.

Following the same convention as \citet{Eliahou2018}, we write
\begin{equation}
	\label{conductor-form}  c = qm - \rho, \qquad 0 \leq \rho < m.
\end{equation}
We call $q$ the conductor depth (which, for the purposes of this paper, will be $4$). Let $D = S \setminus (P \cup \{0\})$ be the set of decomposable elements. We call the generators in $P \cap L$ left primitives and write $e_L = |P \cap L|$.

Now define $D_q = D \cap [c, c + m)$. With this notation, \citet{Eliahou2018} had defined the Eliahou number
\[
	W_0(S) = e_L|L| - q|D_q| + \rho.
\]

Every primitive generator has to be smaller than $c + m$, since $p \geq c + m$ would give $p = m + (p - m)$, which is clearly a contradiction. Hence, all the remaining $e - e_L$ generators lie in $[c, c + m)$. We call these right primitives. The interval $[c, c + m)$ is the disjoint union of these right primitives and $D_q$, so $|D_q| = m - e + e_L$. On subtracting $W_0(S)$ from $W(S)$ and using $c = qm - \rho$, we get
\[
	W(S) - W_0(S) = (e - e_L)(|L| - q).
\]
Since $0, m, 2m, \ldots,(q - 1)m$ all belong to $L$, one has $|L| \geq q$. Thus the right side is always nonnegative, and $W_0(S) \geq 0$ implies Wilf's inequality. Eliahou proved $W_0(S) \geq 0$ when $q \leq 3$ \citep{Eliahou2018}.

Depth four, however, is a very interesting case. Here $W_0$ can be negative. In 2016, Fromentin and Hivert \citep{FromentinHivert2016} reported a computation covering all numerical semigroups of genus at most 60 (roughly 33.47 trillion of them). Of these 33.47 trillion, only \textit{five} had a negative Eliahou number \citep{Delgado2018}.

To add to this mystery, in 2018 Manuel Delgado showed that the Eliahou number can nevertheless be arbitrarily negative. In fact, every integer occurs as the Eliahou number of infinitely many numerical semigroups \citep{Delgado2018}. We could insist that the Eliahou number be \emph{exactly} $-3264$ and we would still have infinitely many examples to choose from.\footnote{For the absolute value, see Eisenbud and Harris :)~\citep{EisenbudHarris2016}.}

But suppose we fix the number of left primitives. In 2019, Eliahou and Fromentin constructed examples at depth four with
\[
	W_0(S) = -\binom{e_L}{3}
\]
for every $e_L \geq 3$. They conjectured that for a given $e_L$ this is as small as $W_0$ can get at depth four \citep{EliahouFromentin2019}. They also made a second conjecture about the minimum of $W_0-\rho$. We will come back to this after introducing the notation it uses.

So with no restrictions whatsoever, we could get $-3264$ infinitely often. Yet with $q=4$ and $e_L=3$, Eliahou and Fromentin conjectured that we cannot get even $-2$ once. We can get $-1$. For instance, take
\[
	T = \langle 14,22,23\rangle \cup [56,\infty).
\]
Here $m=14$, $c=56$ and $\rho=0$. There are $13$ elements of $T$ below $56$ (including $0$), and of the $14$ integers from $56$ to $69$, ten are decomposable. Hence
\[
	W_0(T) = 3\cdot 13 - 4\cdot 10 = -1.
\]
Incidentally, there are three ways of adding two elements of $\{22,23\}$ and four ways of adding three (allowing repetitions and ignoring the order). We get the very same $-1$ on subtracting four from three.

Now this works for the conjectured bound in general. Leave out $m$ and form all possible pairs and triples of the remaining $e_L-1$ left primitives. The number of pairs minus the number of triples is
\[
    \binom{e_L}{2}-\binom{e_L+1}{3}=-\binom{e_L}{3}.
\]
So if we could get $W_0$ to count a pair as $+1$ and a triple as $-1$, we would at least have an explanation for the occurrence of this binomial coefficient. But the same integer may occur several times among these sums and we would have counted it only once in $L$ or $D_4$, if at all.

For a more general background on Wilf's conjecture, please refer to \citet{DelgadoSurvey2020}.

It turns out that we do not even need to count all the left primitives to get a lower bound. In $T$, for instance, once we have counted $22$ in $L$, we are obliged to count $22+14$ and $22+2\cdot14$ as well. So it makes a difference how far below the conductor a primitive lies.

To keep track of this, we use the Ap\'ery set
\[
	A = \ap(S, m) = \{x \in S:x - m \notin S\}.
\]
It consists of the smallest element of $S$ in each residue class modulo $m$, so $|A| = m$. Every primitive generator $p \neq m$ belongs to $A$, since $p - m \in S$ would give the decomposition $p = m + (p - m)$. Thus the primitive nonzero elements of $A$ are exactly $P \setminus \{m\}$, and the number of decomposable nonzero Ap\'ery elements is $m - e$. Now to find out how many times we can add $m$ to an element and still be below $c$, we can just work backwards from $c$, in intervals of length $m$. Since $c=4m-\rho$ at depth four, this gives us the slices
\begin{equation}
	\label{apery-slices}  X_i = A \cap [im - \rho,(i + 1)m - \rho).
\end{equation}
Here $0 \leq i \leq 4$. The same slicing idea was also used in \citet{Eliahou2018}. For $x \in A$, its Ap\'ery column is
\[
	x, x + m, x + 2m, \ldots.
\]
If $x \in X_i$, this column has exactly $4-i$ entries below $c$. In $T$, for instance, $22\in X_1$, so its column contributes $22,36,50$ to $L$. On the other hand, $45\in X_3$ and its column contributes only $45$ (the very next entry is $59$).

Also, every element of $X_1$ is primitive as it is smaller than $2m$, while a sum of two positive elements of $S$ is at least $2m$. Of course, $m$ itself is never in the Ap\'ery set, so $|X_1|+1\leq e_L$. It turns out that we can actually replace $e_L$ by $|X_1|+1$ in the conjectured bound. Our main result is the following.
\begin{theorem}
	\label{main-theorem} If $q = 4$, then
	\[
		W_0(S) \geq - \binom{|X_1| + 1}{3} \geq - \binom{e_L}{3}.
	\]
	For every $e_L \geq 3$, there are examples attaining the second bound.
\end{theorem}
For $e_L=3$ this has a very simple consequence. If we want $W_0$ to be negative, then \emph{both} the left primitives other than $m$ have to lie in $X_1$, since even if one of them is missing we get $W_0(S)\geq 0$. In fact, for $|X_1|\leq 1$ we get Wilf's inequality irrespective of how many left primitives there are in $X_2$ and $X_3$.

In our example $T$, $X_1=\{22,23\}$. The four sums of three elements referred to above are $66,67,68,69$. These are all different even modulo $14$. What is interesting here is that in \emph{every} case of equality in the second bound of Theorem~\ref{main-theorem}, the triple sums have to be different even modulo $m$ (for $e_L\geq 3$).

A set $Y \subseteq \Z/m\Z$, meaning a set of residue classes modulo $m$, is called a $B_3$ set if every sum of three elements of $Y$ is unique except for rearranging the three terms. Repetitions are allowed. We write
\[
	jY = \{y_1 + \cdots + y_j:y_1, \ldots, y_j \in Y\}.
\]
More generally, a $B_h$ set is defined in the same way using sums of $h$ terms \citep{TaoVu}. When $Y \subseteq \Z/m\Z$, we take the sums modulo $m$, and when $Y \subseteq \Z$, we take them in the integers. Thus $2X_1$ and $3X_1$ below are sets of integers.
\begin{theorem}
	\label{equality-theorem-intro} Let $q = 4$ and $e_L \geq 3$. Then
	\[
		W_0(S) = -\binom{e_L}{3}
	\]
	if and only if
	\[
		\rho = 0, \qquad X_1 = (P \cap L) \setminus \{m\},
	\]
	$X_1$ is a $B_3$ set in $\Z/m\Z$, and
	\[
		X_2 = \varnothing, \qquad X_3 = 2X_1, \qquad X_4 \cap D = 3X_1.
	\]

\end{theorem}
Coming back to the second conjecture, \citet{EliahouFromentin2019} said that, for fixed $m$ and $e_L$, the minimum of $W_0 - \rho$ should occur exactly when
\[
	X_1 = (P \cap L) \setminus \{m\}, \qquad X_1\text{ is a }B_3\text{ set modulo }m,
\]
and
\[
	X_2 = \varnothing, \qquad X_3 = 2X_1, \qquad X_4 \cap D = 3X_1.
\]
These are exactly the conditions in Theorem~\ref{equality-theorem-intro} with $\rho=0$ left out. So $T$ should minimize $W_0-\rho$ as well. Yet for the very same $m=14$ and $e_L=3$ we can get $W_0-\rho=-7$. And the semigroup we use to disprove the second conjecture has a \emph{positive} Eliahou number, namely $5$. In Section~5 we give infinitely many counterexamples for every $e_L\geq 3$.

Coming back to the first conjecture, we will often be interested in the pairs obtained by leaving out one of the three primitives in a sum $a+b+c$. For this reason it will be convenient to denote the sum by the cubic $abc$, in which case the pairs we are interested in are simply its quadratic divisors
\[
ab, \qquad ac, \qquad bc,
\]
which stand for $a + b$, $a + c$, and $b + c$.

Most of these cubics do not cause any problem. The interesting case is when the cubic itself gives an element in $X_4$, but each of its three pairs gives an element in $X_3$. We call such a cubic a \emph{wrapped cubic}. In $T$, for instance, $22+22+23=67$ lies in $X_4$, but if we leave out a $22$ we get $45$, and if we leave out the $23$ we get $44$. Both are in $X_3$.

In the count in Section~2 we lose one for every wrapped cubic we choose. Now the same pair may occur in several of these cubics, but we can count its contribution only once. Accordingly, in Section~3 we determine how much larger the number of cubics can be than the number of different pairs occurring in them. This is the cubic shadow bound which we use to prove the main inequality. In Section~4 we go through the proof again to determine when equality holds.

\section{Ap\'ery columns and chosen factorizations}
Throughout the rest of the paper, we assume $q = 4$. Thus
\[
	D_4 = D \cap [c, c + m).
\]
\subsection{Column depth}

We use Eliahou's depth function \citep{EliahouGraph}. For a nonzero Ap\'ery element $x$, let $\delta(x)$ count how many entries of
\[
x, \quad x + m, \quad x + 2m, \quad\ldots
\]
are still below the conductor $c$. In our example $T$, we have $\delta(22)=3$ and $\delta(45)=1$. Their sum $22+45=67$ is already past $56$, so $\delta(67)=0$.

In general, for a nonzero Ap\'ery element $x$ we have
\[
x \in X_i
\quad \Longleftrightarrow \quad
\delta(x) = 4 - i.
\]
Thus $X_1$ has depth $3$, $X_2$ has depth $2$, $X_3$ has depth $1$, and $X_4$ has depth $0$.

This also explains the following count for $L$. The column beginning at $0$ is
\[
0, m, 2m, 3m, \ldots,
\]
and the first four of these lie below the conductor. Every other Ap\'ery element $x$ contributes exactly $\delta(x)$ elements from its column below $c$. These columns together contain all the elements of $S$, with no element appearing in two different columns. Therefore
\begin{equation}
\label{column-count}
|L| = 4 + \sum_{x \in A \setminus \{0\}}\delta(x).
\end{equation}

Since $|D_4|=m-e+e_L$, when we put \eqref{column-count} into the formula for $W_0$, the $4e_L$ we get from the zero column cancels out with the $-4e_L$ from $-4|D_4|$, leaving us with
\begin{equation}
\label{W0-column-formula}
W_0(S)
 = 
e_L\sum_{x \in A \setminus \{0\}}\delta(x) - 4(m - e) + \rho.
\end{equation}

Recall that $m-e$ is just the number of decomposable Ap\'ery elements. So we have a $-4$ for every one of them, including those of depth zero. The idea is to use the depths of the smaller numbers which add up to each such element to make up for this $-4$. There is of course a limit to how often we can do this. In \eqref{W0-column-formula} we have exactly $e_L$ copies of each depth.

For instance, in accounting for $45=22+23$ we have $3+3-4=2$ to spare. But $45$ itself occurs in other sums ($67=22+45$ for instance). In fact, in the count in Section~2.3 we use $\delta(45)$ four times whereas we have only three copies of it. So of the two we had to spare for $45$, we are left with only $2-\delta(45)=1$.

Accordingly, if $x,y$ and $x+y$ are nonzero Ap\'ery elements, we call
\[
\delta(x) + \delta(y) - \delta(x + y) - 4
\]
the defect of this split of $x+y$. For instance, $22+23=45$ gives $3+3-1-4=1$, while $22+45=67$ gives $3+1-0-4=0$.

It is the negative defects that we will have to worry about. We do, however, have a $+\rho$ in \eqref{W0-column-formula}. So if the defect is never less than $-1$, we can afford to have as many as $\rho$ different Ap\'ery elements with such a split. This is the reason for our interest in the residue classes in the following lemma.

\begin{lemma}
	\label{defect-residues}
	The defect is $-1$, $0$, or $1$. When it is $-1$, the residue of $x + y$ modulo $m$ is represented by an integer in $[-2\rho,-\rho)$.
\end{lemma}

\begin{proof}
	This is the depth-four case of Eliahou's depth bound and residue restriction
	\citep{EliahouGraph}. If $x \in X_i$, $y \in X_j$, and $x + y \in X_k$,
	the defect is $k - i - j$. Adding the two slice intervals gives
	\[
		(i + j)m - 2\rho \leq x + y < (i + j + 2)m - 2\rho,
	\]
	so $k$ can only be $i + j - 1$, $i + j$, or $i + j + 1$. But the defect is $-1$ only in the first case, and then $x+y < (i+j)m-\rho$. On subtracting $(i+j)m$ we are left with an integer in $[-2\rho,-\rho)$.
\end{proof}

There is another fact about depth which will appear repeatedly. If $x, y$, and $x + y$ are nonzero Ap\'ery elements, then
\begin{equation}
\label{depth-drop}
\delta(x + y) < \min\{\delta(x), \delta(y)\}.
\end{equation}
Indeed, $y \geq m$, so the column starting at $x + y$ has at least one fewer entry below $c$ than the one starting at $x$. Switching $x$ and $y$ gives the other inequality.

\subsection{Picking one factorization}

We write a factorization $p_1 + \cdots + p_j$ as the formal product $M = p_1\cdots p_j$. The value of $M$ is the sum of its factors, and $\delta(M)$ is the depth of that value.

A factorization of a nonzero Ap\'ery element cannot contain $m$. Otherwise, after removing that $m$, what remains is still in $S$, contradicting the definition of the Ap\'ery set. We note also that every nonempty piece of such a factorization is Ap\'ery. If we could subtract $m$ from the value of the piece and stay in $S$, we could add back the other factors and do the same for the whole value.

Now an Ap\'ery element may have several factorizations. But irrespective of the number of ways in which we got the element, we counted it just once in \eqref{W0-column-formula}. Accordingly, we pick one factorization per nonzero Ap\'ery element. We will repeatedly delete a factor and count the depth of what remains. For this we would like our choices to agree, i.e. if we picked $abc$ for $a+b+c$, then we should have picked $ab$ for $a+b$, $ac$ for $a+c$ and $bc$ for $b+c$.

Following Eliahou's choice of factorizations \citep{EliahouDivsets}, choose a factorization of each nonzero Ap\'ery element having the least possible number of primitive factors. There may still be more than one. In that case, fix a lexicographic order on the exponent vectors and use it to break ties. That is, we go through the primitives in a fixed order and as soon as the exponents differ, we pick the factorization with the smaller exponent. Adding the same factors to both choices makes no difference to which one comes first.

\begin{lemma}
	Every nonempty piece of a chosen factorization is itself chosen for its value.
\end{lemma}

\begin{proof}
	Suppose $M$ is chosen and $N$ is a piece of $M$. If $N$ had a factorization with fewer factors, replacing $N$ inside $M$ would give a shorter factorization of the value of $M$. If $N$ had another factorization of the same length which came earlier in our ordering, the same replacement would give an earlier factorization of the value of $M$. Both contradict the way $M$ was chosen.
\end{proof}

An Ap\'ery element is smaller than $c + m \leq 5m$, and every factor is larger than $m$. It is very clear that even five factors would be too many. For the same reason, a chosen expression with $j$ factors has value greater than $jm$, so its depth is at most $4 - j$. Also, all factors of a decomposable Ap\'ery element are left primitives. If a factor were at least $c$, adding another factor would give a value at least $c + m$.

\subsection{Rewriting \texorpdfstring{$W_0$}{W0}}

Consider $67$ in our example $T$. Since $67=22+45$ and $\delta(22)+\delta(45)=3+1=4$, we seem to have made up for the $-4$ exactly. But for $44=22+22$ and $45=22+23$ we have already used $\delta(22)$ three times, i.e. as many times as we could ($e_L=3$). The same is true of $\delta(23)$ on account of $45$ and $46$.

Now we can avoid using either of them for $67$. Write $67=22+22+23$ and delete one number at a time. In the order in which they are written, we get $45,45,44$. All three have depth one. This leaves us with $1+1+1-4=-1$.

This happens whenever a chosen cubic has depth zero and all three of its pairs have depth one. We denote the set of these wrapped cubics by $\mathcal W$.

There is still a problem. We got $45$ twice from $22+22+23$ and we get it twice again from $22+23+23$. So in avoiding a fourth use of $\delta(22)$, we have ended up using $\delta(45)$ four times. We will therefore have to subtract one copy of $\delta(45)$. This accounts for the $-\delta(p_1p_2)$ in the following proposition.

\begin{proposition}
	\label{W0-deletion-bound}
	One has
	\[
		W_0(S) \geq \rho
		+\sum_{p_1p_2\text{ chosen}}
		\bigl(\delta(p_1) + \delta(p_2) - \delta(p_1p_2) - 4\bigr)
		-|\mathcal W|,
	\]
	where the sum is over all chosen pairs, including squares.
\end{proposition}

\begin{proof}
	Suppose we delete one factor at a time from each chosen factorization having at least two factors, and add up the depths we get. We count repetitions, i.e. $a^2b$ gives us $ab,ab,a^2$.
	
	Now the deletions from $22+22+23$ alone account for only two of the four occurrences of $45$, the other two coming from $22+23+23$. So it is easier to count these backwards. Once we fix the expression $N$ obtained after a deletion, any chosen factorization we could have started with is of the form $Np$ for some left primitive $p$.

	For instance, take $N=ab$ with $a\neq b$. We can get $ab$ twice from $a^2b$ and twice from $ab^2$. But from $abd$, where $d$ is different from both $a$ and $b$, we can get it only once.

	In general, the factor we add to $N$ has to be one of the $e_L-1$ left primitives other than $m$. For each of these we can delete the very copy we added, and we get one extra choice for each copy already in $N$. If the longer expression was never chosen, we get nothing from it. If $N$ has $j$ factors altogether, its depth can therefore be counted at most $e_L - 1 + j$ times.

	But we have only $e_L$ copies of $\delta(N)$ in \eqref{W0-column-formula}. The excess, if any, is at most $(e_L-1+j)-e_L=j-1$ copies. Since we want a lower bound, we can always subtract $(j-1)\delta(N)$, even when we have counted $\delta(N)$ fewer times. For a primitive there is nothing to subtract.

	Accordingly, for each chosen factorization $M=p_1\cdots p_j$ with $j\geq2$, we take
	\begin{equation}
		\label{deletion-contribution}
		\sum_{i = 1}^j\delta(M/p_i) - (j - 1)\delta(M) - 4.
	\end{equation}
	On adding up \eqref{deletion-contribution}, the coefficient of each depth is now at most $e_L$. We have also subtracted $4$ exactly once for each decomposable Ap\'ery element. So by \eqref{W0-column-formula} the sum is at most $W_0(S)-\rho$.

	For a pair, \eqref{deletion-contribution} is exactly its defect. 

	If a cubic has depth one, all three of its pairs must have depth two by \eqref{depth-drop} and the bound $4-j$ above. So we get $6-2-4=0$. If, on the other hand, the cubic has depth zero, each of the three pairs has depth at least one. Even if just one of them has depth two, the three depths add up to at least four. The only case left is a wrapped cubic, which gives $3 - 4 = -1$. 

	Finally, a quartic has depth zero, and each of the four cubics we get on deleting a factor has depth one by
	\eqref{depth-drop}, so it gives $4 - 4 = 0$.

	Putting $\rho$ back gives the claimed inequality.
\end{proof}

\section{Wrapped cubics and their shadows}
We counted four ways of getting $45$ just before Proposition~\ref{W0-deletion-bound}. But all four times we got the very same pair, $22+23$, and in the sum over pairs we get to use its defect only once.

So for a family $\mathcal H$ of cubics, let $\partial\mathcal H$ be the set of all the \emph{different} pairs we get on deleting one factor. For example,
\[
	\partial\{abc\} = \{ab, ac, bc\}, \qquad
	\partial\{a^2b\}=\{a^2,ab\}.
\]
We call this the quadratic shadow of $\mathcal H$.

Our approach here was inspired by Eliahou's use of Macaulay's theorem in his proof for $q=3$ \citep{Eliahou2018}. There he bounds $|3X_1\cap X_3|$ in terms of $|2X_1\cap X_2|$. Here too, given just the number of different pairs we get, we would like to know how many cubics we could have started with.

\subsection{What the \texorpdfstring{$\rho$}{rho} term covers}

Since we lose one for each wrapped cubic as well as for each chosen pair of defect $-1$, we would like to apply Lemma~\ref{defect-residues} to the wrapped cubics also. Of course, the lemma deals with sums of two Ap\'ery elements, but in writing $a+b+c$ as $a+(b+c)$ we do have such a sum, since $b+c$ is itself Ap\'ery. If even one of the three ways of splitting the sum gives a defect of $-1$, then $a+b+c$ belongs to one of the same $\rho$ residue classes as before.

For a wrapped cubic, whichever two factors we put together, their sum has depth one. So if the factor we leave out has depth $d$, the defect of this split is $d+1-0-4=d-3$. Now $d\geq 2$ by \eqref{depth-drop}, since the factor itself belongs to a pair of depth one. So as soon as one of the factors has depth two we have the split we wanted.

The only cubics left out are those for which all three factors have depth three, i.e. all three belong to $X_1$. Let $H$ be the set of these wrapped cubics.

By Lemma~\ref{defect-residues}, both the chosen pairs of defect $-1$ and the wrapped cubics outside $H$ have their values in the same $\rho$ possible residue classes. Since we chose only one factorization per Ap\'ery element, all these values are different. And there is only one Ap\'ery element per residue class. As a result, there can be at most $\rho$ of these pairs and cubics \emph{put together}.

To account for the remaining wrapped cubics, take any pair in $\partial H$. Both factors have depth three and the pair has depth one, so its defect is $3 + 3 - 1 - 4 = 1$. It is the chosen pair for its value, since it occurs inside a chosen cubic. So we get one back for every different pair in $\partial H$, and Proposition \ref{W0-deletion-bound} gives
\begin{equation}
	\label{W0-shadow-start}
	W_0(S) \geq |\partial H| - |H|.
\end{equation}

If we could allot to each cubic in $H$ a different pair from its shadow, we would get $W_0(S)\geq 0$. We already know this is impossible for $T$. In fact, we run out of pairs with just two variables. Take
\[
	\mathcal H = \{x^3, x^2y, xy^2\}.
\]
Then
\[
	\partial\mathcal H = \{x^2, xy, y^2\}.
\]
It is interesting that we have already exhausted all the pairs on $x$ and $y$ although we have left out $y^3$. There is, of course, no very good reason for leaving out $y^3$. Adding it makes no difference to the shadow, since its only quadratic divisor $y^2$ was already there on account of $xy^2$.

Put $x=22$ and $y=23$. In $T$ the three pairs give $44,45,46$ and the four cubics give $66,67,68,69$. So by \eqref{W0-shadow-start}, $W_0(T)\geq 3-4=-1$. We have thus proved that $W_0(T)$, which we calculated to be $-1$ in the introduction, is at least $-1$.

Thus the number of cubics can be larger than the number of quadratic pieces, and we need to bound how much larger it can be.

\subsection{The cubic shadow count}

We can now go back to the count in the introduction, with one difference. We need only the $n=|X_1|$ elements of $X_1$. Taking all possible cubics on these $n$ variables, we get $\binom{n+2}{3}$ cubics and $\binom{n+1}{2}$ pairs, i.e. exactly $\binom{n+1}{3}$ more cubics than pairs.

But it is by no means clear that the difference is largest when we take all the cubics. In removing a cubic we may lose more than one pair from the shadow (in which case the difference actually increases). So we will count how often any one pair can occur.

\begin{lemma}
	\label{cubic-shadow-lemma}
	Let $\mathcal H$ be a family of degree three monomials in a finite set $V$ of variables. Then
	\begin{equation}
		\label{shadow-difference}
		|\mathcal H| - |\partial\mathcal H| \leq \binom{|V| + 1}{3}.
	\end{equation}
	If $|V| \geq 2$, equality holds exactly when $\mathcal H$ contains all cubics on $V$.
\end{lemma}

\begin{proof}
	There is nothing to prove when $V$ is empty. Otherwise we count deletions as in Proposition~\ref{W0-deletion-bound}, this time without counting depths. Each cubic gives three deletions, even $x^3$. Now fix a pair in the shadow. There are $|V|$ choices for the variable to add to it, and we get two extra ways of deleting a factor because of the two factors already in the pair. This works even for $x^2$, since on adding $x$ we get $x^3$ and can delete any of the three copies of $x$. So each pair can occur at most $|V|+2$ times, giving
	\[
		3|\mathcal H| \leq (|V| + 2)|\partial\mathcal H|.
	\]
	There are at most $\binom{|V| + 1}{2}$ different pairs. So
	\[
		|\mathcal H| - |\partial\mathcal H|
 \leq \frac{|V| - 1}{3}|\partial\mathcal H|
 \leq \frac{|V| - 1}{3}\binom{|V| + 1}{2}
 = \binom{|V| + 1}{3}.
	\]

	If $|V| \geq 2$ and equality holds, every possible pair must be present and each pair must reach the maximum $|V| + 2$ deletions. That means we can add any variable to any pair and the resulting cubic will be in $\mathcal H$. Thus all cubics are present. The converse follows by direct counting.
\end{proof}

\begin{proof}[Proof of Theorem \ref{main-theorem}]
	The cubics of $H$ use variables from $X_1$. Every element of $X_1$ is a left primitive different from $m$, so $|X_1| \leq e_L - 1$. Using
	\eqref{W0-shadow-start} and Lemma \ref{cubic-shadow-lemma}, we get
	\[
		W_0(S) \geq |\partial H| - |H| \geq - \binom{|X_1| + 1}{3} \geq - \binom{e_L}{3}.
	\]
	For every $e_L \geq 3$, the construction in
	\citet{EliahouFromentin2019} has $\rho = 0$ and attains the last
	bound.
\end{proof}

We need not have equality to exhaust all the pairs. Suppose, for instance, that $e_L=28$ and $W_0(S)=-3264$. Then $|X_1|=27$, and the preceding count gives
\[
	3264 \leq |H|-|\partial H| \leq \frac{26}{3}|\partial H|.
\]
So of the $378$ possible pairs we have at least $377$. But if even one were missing, we would have to leave out all $27$ cubics containing it. This would leave us with at most $3627$ cubics, whereas we need at least $3641$.

\section{Equality in the bound}

In $T$, we needed all four cubics on $22$ and $23$ to get the difference of one between the number of cubics and the number of pairs. By Lemma~\ref{cubic-shadow-lemma}, the same thing happens in general. To attain
\[
	W_0(S) = - \binom{e_L}{3}
\]
with $e_L\geq 3$, we will need \emph{every} cubic on the $e_L-1$ left primitives other than $m$. This tells us almost everything about the Ap\'ery slices.

There is still the condition $\rho=0$ to be accounted for. Once we know the sizes of the slices we can calculate $W_0-\rho$ directly, and we already know $W_0$ by assumption. For this we will need the following two column counts.

\begin{lemma}
	\label{column-counts-lemma}
	At conductor depth four,
	\begin{align}
		|L|
		& = 4 + 3|X_1| + 2|X_2| + |X_3|,
		\label{count-L}\\
		|D_4|
		& = 1 + |X_1| + |X_2| + |X_3| + |X_4 \cap D|.
		\label{count-D4}
	\end{align}
\end{lemma}

\begin{proof}
	The zero column contributes
	\[
		0, m, 2m, 3m
	\]
	to $L$. A column beginning in $X_i$ contributes $4 - i$ elements below the conductor, which gives \eqref{count-L}.

	Now there is exactly one number from each column in $[c,c+m)$. For $x\in X_1$ this number is $x+3m$, for $x\in X_2$ it is $x+2m$ and so on. Hence we get the disjoint union
	\[
		D_4 = 
		\{4m\}
		\mathbin{\dot \cup }(X_1 + 3m)
		\mathbin{\dot \cup }(X_2 + 2m)
		\mathbin{\dot \cup }(X_3 + m)
		\mathbin{\dot \cup }(X_4 \cap D).
	\]
	The first four parts are decomposable because each element lies above its Ap\'ery representative by a positive multiple of $m$. This gives
	\eqref{count-D4}.
\end{proof}

\begin{theorem}
	\label{all-equality-cases}
	Suppose $q = 4$ and $e_L \geq 3$. Then
	\[
		W_0(S) = -\binom{e_L}{3}
	\]
	if and only if the following conditions hold.
	\begin{enumerate}
		\renewcommand{\labelenumi}{(\roman{enumi})}
		\item $\rho = 0$
		\item $X_1 = (P \cap L) \setminus \{m\}$
		\item $X_1$ is a $B_3$ set in $\Z/m\Z$
		\item
		      \[
			      X_2 = \varnothing,
			      \qquad
			      X_3 = 2X_1,
			      \qquad
			      X_4 \cap D = 3X_1.
		      \]
	\end{enumerate}
\end{theorem}

\begin{proof}
	Assume first that
	\[
		W_0(S) = -\binom{e_L}{3}.
	\]
	The chain used in the proof of Theorem \ref{main-theorem} was
	\[
		W_0(S) \geq |\partial H| - |H|
 \geq - \binom{|X_1| + 1}{3}
 \geq - \binom{e_L}{3}.
	\]
	The first and last quantities are equal, so every inequality in the chain is an equality. Since $e_L \geq 3$, this gives $|X_1| = e_L - 1 \geq 2$. These are all the left primitives other than $m$, which proves (ii). Equality in Lemma
	\ref{cubic-shadow-lemma} then says that $H$ contains every triple of factors
	from $X_1$, and $\partial H$ contains every pair.

	For example, if $X_1 = \{a, b\}$, then
	\[
		\partial H = \{a^2, ab, b^2\},
		\qquad
		H = \{a^3, a^2b, ab^2, b^3\}.
	\]

	To prove (iii), take two sums of three elements of $X_1$ which are equal modulo $m$. Since both cubics are in $H$, both sums are Ap\'ery. As there is only one Ap\'ery element in each residue class, the two sums are actually equal as integers.

	Even so, equality of the two sums by itself does not imply (iii). The same integer may have several factorizations. Here, however, \emph{both} factorizations were chosen, and we chose only one per Ap\'ery element. So the two triples are the same up to a rearrangement. This proves (iii).

	Every factor of a decomposable Ap\'ery element must now be in $X_1$. We already have every possible pair in $\partial H$ and every possible triple in $H$, so the pairs have depth one and the triples have depth zero. This also rules out a fourth factor. The first three would already add up to at least $c$, and adding a fourth would take us to $c+m$ or beyond. This leaves just the pairs and the triples, giving
	\[
		X_2 = \varnothing, \qquad X_3 = 2X_1, \qquad X_4 \cap D = 3X_1.
	\]
	This proves (iv).

	After this, all that remains is to determine $\rho$, which we can do by counting the pairs and triples directly. The $B_3$ property gives us the $B_2$ property as well (just add the same element of $X_1$ to both sides of an equality of pair sums). Since
	\[
		|X_1| = e_L - 1,
	\]
	we have $e_L-1$ elements to choose from, and we are allowed to use the same element twice or even three times. So
	\[
		|X_2| = 0,
		\qquad
		|X_3| = \binom{e_L}{2},
		\qquad
		|X_4 \cap D| = \binom{e_L + 1}{3}.
	\]

	Lemma \ref{column-counts-lemma} now gives
	\begin{align*}
		|L|
		& = 4 + 3(e_L - 1) + \binom{e_L}{2}, \\
		|D_4|
		& = 1 + (e_L - 1) + \binom{e_L}{2} + \binom{e_L + 1}{3}.
	\end{align*}
	Substituting these counts gives
	\begin{equation}
		\label{direct-equality-count}
		W_0(S) - \rho
 = 
		e_L|L| - 4|D_4|
 = 
		-\binom{e_L}{3}.
	\end{equation}
	But we assumed
	\[
		W_0(S) = -\binom{e_L}{3}.
	\]
	Comparing the two equalities gives
	\[
		\rho = 0,
	\]
	which proves (i).

	Conversely, suppose (i)--(iv) hold. By (ii), $|X_1| = e_L - 1$. The $B_3$ property implies the $B_2$ property, so (iii) and (iv) give
	\[
		|X_2| = 0,
		\qquad
		|X_3| = \binom{e_L}{2},
		\qquad
		|X_4 \cap D| = \binom{e_L + 1}{3}.
	\]
	The same calculation as above therefore gives
	\[
		W_0(S) - \rho = -\binom{e_L}{3}.
	\]
	Condition (i) says $\rho = 0$, and hence
	\[
		W_0(S) = -\binom{e_L}{3}.
	\]
\end{proof}

\section{Counterexamples to the second conjecture}

We shall now need a second example.

The second conjecture concerns the minimum of $W_0 - \rho$. At conductor depth four,
\[
	W_0(S) - \rho = e_L|L| - 4|D_4|.
\]
Thus for fixed $m$ and $e_L$ we would like to have as many decomposable elements in $[c,c+m)$ as possible without having too many elements below $c$. In fact, in the example in the introduction it is possible to decrease $|L|$ by two without changing $|D_4|$ at all.

To see this, consider the following two semigroups, the second of which is our original example.
\[
	S = \langle14, 16, 19\rangle \cup [44, \infty)
	\quad\text{and}\quad
	T = \langle14, 22, 23\rangle \cup [56, \infty).
\]
Both have multiplicity $14$, depth four and three left primitives. For $S$,
\[
	L = \{0, 14, 16, 19, 28, 30, 32, 33, 35, 38, 42\}
\]
and
\[
	D_4 = \{44, 46, 47, 48, 49, 51, 52, 54, 56, 57\}.
\]
Here
\[
	\rho = 56 - 44 = 12
\]
and
\[
	W_0(S) = 3\cdot11 - 4\cdot10 + 12 = 5.
\]
Thus
\[
	W_0(S) - \rho = -7.
\]

For $T$,
\[
	X_1 = \{22, 23\},
	\qquad
	X_2 = \varnothing,
\]
\[
	X_3 = \{44, 45, 46\},
	\qquad
	X_4 \cap D = \{66, 67, 68, 69\}.
\]
Thus $T$ satisfies all the conditions in the second conjecture. Here $\rho = 0$ and
\[
	W_0(T) = W_0(T) - \rho = -1.
\]
So in this pair the semigroup with the smaller value of $W_0 - \rho$ actually has the larger value of $W_0$.

Notice that $|D_4|=10$ in both cases. It is $|L|$ that has gone down from $13$ to $11$, which accounts for the entire difference of $3\cdot 2=6$ between the two values of $W_0-\rho$.

Take $44$ for instance. It is decomposable in both semigroups. In $T$ we have $44=22+22$ and $44\in L$. In $S$ we have $44=14+14+16$ and $44$ is the conductor itself, so $44\in D_4$. Thus, in computing $W_0-\rho$, the very same $44$ contributes $3$ in $T$ and $-4$ in $S$. The difference on account of $44$ alone is seven (the net difference is six).

Now $44$ is also the third entry in the Ap\'ery column beginning at $16$. In $T$ we could add $14$ twice to each of $22$ and $23$ and still be below the conductor. But in $S$, on adding $14$ twice to $16$ and $19$, we get $44$ and $47$ respectively. As a result, we lose the third entry from \emph{both} columns as far as $L$ is concerned. The zero column still contributes four elements to $L$ and the three columns beginning at $32,35,38$ contribute one each, just as those beginning at $44,45,46$ did in $T$.

This suggests putting all the left primitives other than $m$ in $X_2$ instead of $X_1$. If we can keep the other counts the same, we save one element per such column, i.e., $e_L-1$ elements in all. This would bring $W_0-\rho$ down by exactly $e_L(e_L-1)$, since we multiply $|L|$ by $e_L$.

For this we want $p+2m\geq c$ for every left primitive $p\neq m$. So let us take $c$ as small as possible. At depth four $c>3m$. We cannot take $c=3m+1$ since $3m$ itself is in $S$ and $c-1$ must be missing. This leaves $3m+2$ as our first choice (which is precisely how we get $44$ for $m=14$).

Now $m+1$ has to be left out since otherwise $(m+1)+2m=3m+1$ would be in $S$. So if we write the left primitives as $m+b$ with $b\in B$, we want $0\in B$ and $1\notin B$. We use a $B_3$ set to keep the triple sums different. For convenience we also impose $3\max B<m$, so that all the triple sums of left primitives are below $4m$. In our small example $B=\{0,2,5\}$ and $3\max B=15>14$, which is why we checked it separately.

\begin{theorem}
	\label{shift-construction}
	Let $B \subseteq \N$ be a finite $B_3$ set, with sums taken in the integers, and suppose $|B| \geq 2$. Assume
	\[
		0 \in B,
		\qquad
		\min(B \setminus \{0\}) \geq 2,
		\qquad
		m > 3\max B.
	\]
	Here
	\[
		m + B = \{m + b:b \in B\}.
	\]
	Then
	\[
		S = \langle m + B\rangle \cup [3m + 2, \infty)
	\]
	is a numerical semigroup satisfying
	\begin{align}
		c& = 3m + 2,
		&
		q& = 4,
		&
		\rho& = m - 2,
		&
		e_L& = |B|,
		\label{shifted-data}\\
		|L|
		& = 
		|B| + 2 + \binom{|B| + 1}{2},
		&
		|D_4|
		& = 
		\binom{|B| + 2}{3}.
		\label{shifted-counts}
	\end{align}
	The first three nonzero Ap\'ery slices and the decomposable part of the fourth are
	\begin{equation}
		\label{shifted-slices}
		\begin{aligned}
			X_1& = \varnothing,
			&
			X_2& = m + (B \setminus \{0\}), \\
			X_3& = 2m + (2B \setminus B),
			&
			X_4 \cap D& = 3m + (3B \setminus 2B).
		\end{aligned}
	\end{equation}
	So
	\begin{equation}
		\label{shifted-W0}
		W_0(S) - \rho
 = 
		-\binom{|B|}{3} - |B|(|B| - 1).
	\end{equation}
\end{theorem}

\begin{proof}
	The multiplicity is $m$. The union defining $S$ is closed under addition and contains every integer from $3m + 2$ onward. Since $3\max B < m$, every element $m + b$ with $b \in B$ lies below $2m$. Any sum of two positive elements of $S$ is at least $2m$, so every element of $m + B$ is primitive.

	To prove that $c=3m+2$, all we have to check now is that we missed $3m+1$. A sum of at most two elements of $m + B$ is smaller than $3m$, since
	\[
		2m + 2\max B < 3m.
	\]
	A sum of three has the form
	\[
		3m + t,
		\qquad t \in 3B.
	\]
	It cannot equal $3m + 1$, because every positive element of $B$ is at least $2$. A sum of four or more elements is at least $4m$. Hence
	\[
		3m + 1 \notin \langle m + B\rangle.
	\]
	Thus
	\[
		c = 3m + 2.
	\]
	Since $3m < c < 4m$, this gives
	\[
		q = 4,
		\qquad
		\rho = 4m - c = m - 2.
	\]

	We next count the elements below the conductor. They are
	\[
		\{0\},
		\qquad
		m + B,
		\qquad
		2m + 2B,
		\qquad
		\{3m\}.
	\]
	Indeed, every two-factor sum lies below $3m$. A three-factor sum is $3m + t$. If $t > 0$, then $t \geq 2$ and the value is at least the conductor, so the only three-factor sum in $L$ is $3m$.

	In this case we can use $0$ to see that $B$ is also a $B_2$ set. If
	\[
		b_1 + b_2 = b_3 + b_4,
	\]
	then adding $0 \in B$ to both sides gives two equal triple sums, so the two pairs agree up to rearranging their terms. Thus
	\[
		|2B| = \binom{|B| + 1}{2}.
	\]
	The four displayed parts of $L$ lie in separate ranges, so
	\[
		|L|
 = 
		1 + |B| + \binom{|B| + 1}{2} + 1.
	\]
	The primitive elements below the conductor are exactly the elements of $m + B$, and hence
	\[
		e_L = |B|.
	\]
	This proves \eqref{shifted-data} and the formula for $|L|$ in
	\eqref{shifted-counts}.

	Having counted the elements below the conductor, we can now go through the Ap\'ery slices one by one. Since $\rho = m - 2$, the first slice comes from $[2, m + 2)$. The only positive element of $S$ there is $m$, which is not Ap\'ery because $m - m = 0 \in S$. Hence $X_1 = \varnothing$.

	The next slice comes from $[m + 2, 2m + 2)$. Each $m + b$ with $b \in B \setminus \{0\}$ lies there and is Ap\'ery, since $b \notin S$. The only other possible element is $2m$, which is not Ap\'ery. Therefore
	\[
		X_2 = m + (B \setminus \{0\}).
	\]

	Now consider a two-factor sum
	\[
		2m + t,
		\qquad t \in 2B.
	\]
	Since $2\max B < m$, we have $t < m$. Thus $m + t < 2m$, and below $2m$ the only positive elements of $S$ are those in $m + B$. Consequently
	\[
		2m + t \in A
		\quad \Longleftrightarrow \quad
		m + t \notin S
		\quad \Longleftrightarrow \quad
		t \notin B.
	\]
	The remaining element $3m$ in the third slice is not Ap\'ery, since $3m - m = 2m \in S$. Hence
	\[
		X_3 = 2m + (2B \setminus B).
	\]

	It remains to look at $D_4$. A decomposable element in
	\[
		[3m + 2, 4m + 2)
	\]
	cannot have a factor as large as $3m+2$, since even adding $m$ to it would take us out of this interval. So it must be a sum of elements of $m+B$.

	Three factors give
	\[
		3m + (3B \setminus \{0\}).
	\]
	Since $3\max B < m$, all these values are below $4m$. We can even use four factors, but only if all four are $m$. Otherwise at least one of them is $m+2$ or more, and we are already at $4m+2$ or beyond. Putting these two cases together, we get
	\[
		D_4 = 
		\bigl(3m + (3B \setminus \{0\})\bigr)
		\mathbin{\dot \cup }
		\{4m\}.
	\]
	We missed just one triple sum, $3m$, and got $4m$ in its place. Since $B$ is a $B_3$ set,
	\[
		|3B| = \binom{|B| + 2}{3},
	\]
	and hence
	\[
		|D_4|
 = 
		(|3B| - 1) + 1
 = 
		\binom{|B| + 2}{3}.
	\]

	For $t \in 3B$, again $t < m$. Thus
	\[
		3m + t \in A
		\quad \Longleftrightarrow \quad
		2m + t \notin S
		\quad \Longleftrightarrow \quad
		t \notin 2B.
	\]
	The element $4m$ is not Ap\'ery because $3m \in S$. Therefore
	\[
		X_4 \cap D = 3m + (3B \setminus 2B).
	\]
	This completes \eqref{shifted-slices}.

	Finally, using $e_L = |B|$ and the two counts gives
	\begin{align*}
		W_0(S) - \rho
		& = 
		|B|\left(|B| + 2 + \binom{|B| + 1}{2}\right)
		-4\binom{|B| + 2}{3}\\
		& = 
		-\binom{|B|}{3} - |B|(|B| - 1).
	\end{align*}
	This is \eqref{shifted-W0}.
\end{proof}

Recall that the second conjecture fixes both $m$ and $e_L$, so we still need to compare the two values at the same parameters.

For any $e_L\geq 3$, take
\[
	B = \{0\} \cup \{2\cdot4^j:0 \leq j \leq e_L - 2\}.
\]
The reason for using powers of $4$ here is best seen by trying powers of $3$. We would have $0,2,6\in B$ for every $e_L\geq 3$, and $2+2+2=6+0+0$. With powers of $4$, even adding the same power three times gives no carry. So after dividing the elements of $B$ by $2$, the base $4$ digits of a triple sum tell us how many times we used each power. The number of zeros is whatever remains to make three terms. This proves that $B$ is a $B_3$ set.

For the comparison, use the set of offsets $B \setminus \{\max B\}$ in Eliahou and Fromentin's construction \citep{EliahouFromentin2019}. Choose their parameter $k$ to be a fixed odd integer larger than the largest remaining offset. Then for every sufficiently large odd $m$ we have $m>3\max B$ and all the conditions of their construction hold as well. At each such $m$ the two semigroups have $e_L$ left primitives. Their semigroup has conductor $4m$ and $W_0 - \rho = -\binom{e_L}{3}$, and it satisfies the conditions in the second conjecture by Theorem \ref{all-equality-cases}. 
But for our semigroup, \eqref{shifted-W0} gives
\[
	W_0(S)-\rho=-\binom{e_L}{3}-e_L(e_L-1).
\]
So the difference is exactly $e_L(e_L-1)$, i.e. the six we got in our small example when $e_L=3$. Since this works for every sufficiently large odd $m$, we get infinitely many counterexamples for each $e_L\geq 3$.

\section*{Statements and Declarations}

\noindent\textbf{Competing interests.} The author declares no competing interests.

\noindent\textbf{Funding.} The author received no external funding for this research.

\noindent\textbf{Declaration of Generative AI Use.} No AI tools were used in the preparation of this paper.

\end{document}